\documentclass[]{paper}

\title{Self-similar Orbits in the Kepler--Heisenberg Problem}

\author[]{Holger R.\ Dullin}
\author[]{Jonathan H.\ Skelton\thanks{Email: jonathan.skelton@sydney.edu.au} \phantom{}}

\affil[]{
School of Mathematics and Statistics, The University of Sydney, Australia}

\date{\normalsize\today}
\begin{document}

\pagenumbering{arabic}

\maketitle

\vspace{-1em}

\begin{abstract}
We consider the Kepler problem posed on the Heisenberg geometry.  This Hamiltonian system exhibits novel self-similar orbits and is completely integrable on the zero-energy level set.  We prove the existence of self-similar orbits and determine their geometric properties, up to collision, via rotation numbers and dilation numbers on the cylinder \(S^1\times S^1\times \R\).  We prove that (quasi-)periodic orbits are uniquely classified by a rotation number \(R \in (-1,1) \).  Finally, we show that every orbit is either (quasi-)periodic or has finite time blow-up.
\end{abstract}

\section{Introduction}

In the framework of geometric mechanics, the Kepler problem 
is a Hamiltonian system on Euclidean space with a central \(1/r\)-potential.
The orbits inherit the symmetries of the isometry group of \(\R^2\), and this is reflected in Kepler's three laws of planetary motion.
It is then natural to ask, what is the Kepler problem on non-Euclidean spaces?

In \cite{Montgomery_2015}, Montgomery and Shanbrom posed the Kepler problem on the Heisenberg group \(\HG\).
The Heisenberg group is the simplest example of a sub-Riemannian geometry; 
these spaces are essentially Riemannian manifolds with restricted motion.
For more details, see \cite{montgomery-subriemannian} or \cite[Chapter~2]{LeDonne2025}.
For general energy levels, the dynamics of the Kepler--Heisenberg problem remains an open problem, and
the system is globally non-integrable \cite{Maciejewski2021NonIntegrable}.

\begin{figure}[htbp]
    \centering
    \begin{subfigure}[]{0.4\linewidth}
        \centering
        \includegraphics[width=\linewidth]{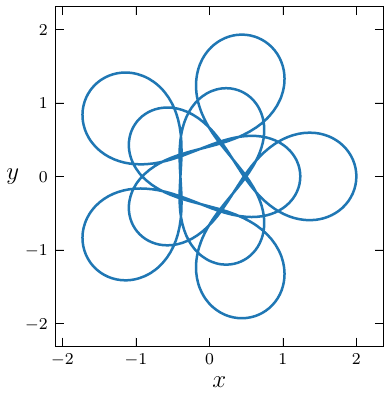}
        \caption{Rotation Number \(R = 4/5\)}
    \end{subfigure}
    \hspace{0.06666\linewidth}
    \begin{subfigure}[]{0.4\linewidth}
        \centering
        \includegraphics[width=\linewidth]{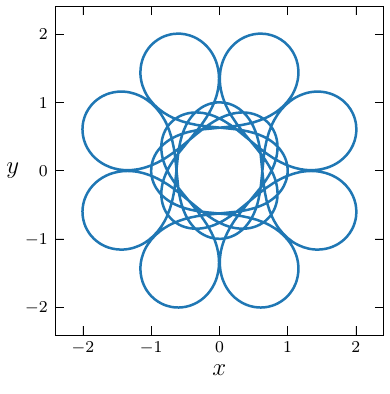}
        \caption{Rotation Number \(R = 5/8\)}
    \end{subfigure}
    \caption{
    Examples of periodic orbits projected onto the \(xy\)-plane.
    }
    \label{fig:periodic-orbits}
\end{figure}

However, the zero-energy manifold is completely integrable.
Strikingly, these orbits are observed to be self-similar \cite{Dods_2021}, see Figure~\ref{fig:self-sim-orbits} for an example.
Dods and Shanbrom \cite{Dods_2021} define \emph{self-similar orbits} to be orbits that are periodic modulo \emph{dilations}, \emph{rotations}, and \emph{time reparametrisation}.
These orbits stratify into three families:  past-colliding, future-colliding, or quasi-periodic.
Moreover, periodic orbits occur only for zero energies \cite{Montgomery_2015}.
Periodic orbits with \(k\)-fold symmetry were proven to exist in \cite{Shanbrom_2014}, and numerical methods in \cite{Dods_2018} suggests that periodic orbits are parametrised by rational numbers in \([0,1)\), and example orbits are illustrated in Figure~\ref{fig:periodic-orbits}. 
However, self-similarity was only proven for a special class of orbits \cite{Dods_2021}, and no analytic description of where periodic orbits occur was given.

In this paper, we extend the results on self-similarity to almost every zero-energy orbit.
We determine the rotation number that classifies the periodic orbits, explaining their symmetries.
The Hamiltonian that we consider in this paper is constructed from a variational problem on sub-Riemannian geometry \cite{Montgomery_2015}.
An inequivalent approach is to study the dynamics resulting from the non-holonomic constraint of the Heisenberg group \cite{Basalaev_2024}.

\paragraph{Hamiltonian and Symmetries.}

Let \((x,y,z)\) be global coordinates on \(\HG\).
The Heisenberg group \(\HG\) can then be treated as \(\R^3\), with curves subject to the non-holonomic constraint \(\intd z = \frac{1}{2}(x\intd y - y \intd x)\).
In geometric mechanics, phase space is constructed on the cotangent bundle of \(\HG\) and the Hamiltonian takes the form \(H=K+U\).
Here the kinetic energy \(K\) generates sub-Riemannian geodesic flow.
In Montgomery and Shanbrom's formulation, the Kepler--Heisenberg potential \(U\) is chosen to be the fundamental solution to the Heisenberg sub-Laplacian.

On the cotangent bundle \(T^*\HG\), and in Cartesian coordinates \((x,y,z,p_x,p_y,p_z)\), the Kepler--Heisenberg Hamiltonian is
\begin{equation}
    H = \frac{1}{2} \left(
        (p_x-\tfrac{1}{2} y p_z)^2
        +
        (p_y+\tfrac{1}{2} x p_z)^2
        \right)
        -
        \frac{1}{2}\frac{1}{\sqrt{(x^2+y^2)^2 + 16z^2} }.
\end{equation}
Here we have chosen units %(rescaled momenta and the Hamiltonian) 
to remove a factor of \(1/4\pi\) from the potential.
The Hamiltonian \(H\) is singular at the origin, so we remove this point from the manifold \(\HG\).
The system is Liouville integrable when \(H=0\), with integrals of motion \(H\), \(J = xp_y - yp_x\), and \(W = xp_x + yp_y + 2zp_z\).
The Poisson brackets are
\(\{J,H\}=0\),
\(\{W,H\} = 2H\),
and
\(\{J,W\}=0\).
In Section~\ref{sec:reconstruction} we  show that  the integrals \(H,J,W\) are functionally independent and hence the system is Liouville integrable on \(\{H=0\}\).

To see where the integrals come from, consider the corresponding symmetries.
On phase space,
the angular momentum \(J\) generates plane rotations \(\Phi_J^\theta\) and the Heisenberg dilational momentum \(W\) generates dilations \(\Phi_W^s\).
These act as
%(Flow of dilational momentum \(p_s\))
\begin{subequations}
\label{eqn:groupaction}
\begin{align}
    \Phi_W^s(\mathbf{x},z,\mathbf{p},p_z)
    &=
    \left(
    \lambda\mathbf{x}, \lambda^{2} z,
    \lambda^{-1} \mathbf{p}, \lambda^{-2} p_z
    \right),\\[0.5em]
%(Flow of momenta angular momentum \(p_\theta\))
    \Phi_J^\theta(\mathbf{x},z,\mathbf{p},p_z)
    &=
    \left(
    R(\theta)\mathbf{x}, z,
    R(\theta) \mathbf{p}, p_z
    \right),
\end{align}
\end{subequations}
where \(\lambda=e^{s}\), \(R(\theta)\) is the \(2\times2\) rotation matrix with angle \(\theta\), \(\mathbf{x}=(x,y)\), and \(\mathbf{p} = (p_x,p_y)\).
These maps are symplectomorphisms of \(T^*\HG\), and satisfy
\(H \circ \Phi_J^\theta = H\) and \(H \circ \Phi_W^s = \lambda^{-2} H\), and are thus symmetries of \(H\) when \(H=0\).

The symmetries of \(H\) are symmetries of the ambient geometry \(T^*\HG\).
As a Carnot group, the Heisenberg group possesses a dilational symmetry, known as \emph{Carnot dilation}.
This is a non-isotropic scaling \(\delta_\lambda\)  that acts on \(\HG\) as
\begin{equation}
    \delta_\lambda(x,y,z) = (\lambda x,\lambda y,\lambda^2 z).
\end{equation}
For more information on Carnot groups see, for example,  \cite{montgomery-subriemannian} and \cite[Chapter~11]{LeDonne2025}.

\paragraph{Rotation and Dilation Numbers.}

Carnot dilation gives a natural way to extend self-similarity from Euclidean space to the Heisenberg group \(\HG\).
We define a curve  in the Heisenberg group \(\HG\) as 
\emph{self-similar} if it is invariant up to reparametrisation under the map 
\(\Phi_W^{ 2\pi d}\circ \Phi_J^{2\pi r}\), 
where \(r\) and \(d\) are real constants. For strict self-similarity one would require \(d \neq  0\).

One main result of this paper is that the self-similarity constant \(r\) equals the ratio of frequencies \(R\) for motion on a 2-torus \(T^2\) in a Liouville integrable system.
Geometrically \(R\) is the \emph{rotation number} of an orbit on the torus.
The idea of a rotation number generalises to non-compact orbits on the cylinder 
\(S^1\times \R\), and we call this quantity a \emph{dilation number}  \(D\).
If an orbit on \(T^2\) has a rational rotation number then it is periodic on \(T^2\).
The rotation number of an orbit on \(T^2\) is a topological invariant.
Due to non-compactness, the dilation number is not a topological invariant of the orbit on the cylinder. 
The main result also establishes that \(d=D\).
The sign of the dilation number
implies
the orbits are either future-colliding, past-colliding, or quasi-periodic,
corresponding to a positive, negative, or zero dilation number.

\paragraph{Symmetry Reduction.}
To construct the rotation and dilation numbers we  use a canonical coordinate system \((s,\theta,u)\) in which the integrals \(J,W\) are conjugate momenta \cite{Dods_2021}:
\begin{equation}
\label{eqn:coordtrafo}
    s = \frac{1}{4} \log\left( (x^2+y^2)^2 + 16z^2 \right),
    \qquad
    \theta = \arg(x+i y), 
    \qquad
    %\text{ and }\qquad
    %
    u = \arctan\left(4z/(x^2+y^2)\right),
\end{equation}
\begin{equation}
    p_s = W, \qquad
    p_\theta = J, \qquad \text{ and } \qquad
    p_u = \frac{1}{4} p_z (x^2+y^2) - 2z \frac{x p_x + y p_y}{x^2 + y^2}.
\end{equation}
This coordinate system is singular along the \(z\)-axis.
In the symmetry adapted coordinates
%\((s,\theta,u,p_s,p_\theta,p_u)\), 
the existence of self-similar orbits becomes clear. 
The symmetries \(\Phi_W^{2\pi d},\Phi_J^{2\pi r}\) respectively shift coordinates \(s,\theta\), with all other variables invariant;
\(d,r\) are the change \(\Delta s,\Delta\theta\) after some period \(T\) in the symmetry reduced system.
Using reconstruction of the orbits from 1-degree of freedom to 3-degrees of freedom we show in Theorem~\ref{thm:self-sim-orbits} that 
\(
    \gamma(t+T) = \Phi_W^{2\pi D} \circ \Phi_J^{2\pi R} \circ \gamma(t)
\),
%where \(\Delta s\) and \(\Delta \theta\) is the change in coordinates per \(T\). 
and self-similarity follows from that.

The structure of the paper is as follows.
In Section~\ref{sec:reduced-system} we reduce the system to a one-degree of freedom system in \((u,p_u)\) and show that almost every orbit is periodic in the reduced system.
We then reconstruct the orbit in full phase space in Section~\ref{sec:reconstruction}.
We compute \(R = R(j,w)\) and \(D = D(j,w)\) and describe analytic properties of these functions.
Periodic orbits are discussed in Section~\ref{sec:periodic-subsystem}, and their classification is stated in Theorem~\ref{thm:quasi-periodic-orbits}.
The fact that the symmetry flow maps are dilations and rotations implies that the orbits are self-similar, and this is described in Section~\ref{sec:self-sim}.
The symmetry reduction includes a rescaling of time, and the transformation back to original time is discussed in Section~\ref{sec:time-transform}. 
We show that all dilating orbits exhibit finite time blow up.

\section{Reduced 1-degree of freedom System}

\label{sec:reduced-system}

In this paper, we consider the zero energy level set \(\{H=0\}\).
On the cotangent bundle \(T^*\HG\), the Hamiltonian in 
(\(s,\theta,u, p_s,p_\theta,p_u\))
variables is \(H = e^{-2s}G\), where
\begin{equation}
    \label{eqn:hamiltonian}
    G = 
    \frac{1}{2}
    (p_\theta+2p_u)^2\cos u
    + \frac{1}{4}V(u;p_\theta,p_s) \sec u
\end{equation}
% and the semicolon indicates parameters.
and \(V(u)\) is the smooth periodic function 
\begin{equation}
    \label{eqn:potential}
    V(u;j,w) = 2(w\cos u + j\sin u)^2 - 2\cos u.
\end{equation}

When time is rescaled by \(dt/d\tau = e^{2s}\), the function \(G\) becomes the Hamiltonian on the level set \(\{H=0\}\).
We refer to this new time as \(\tau\)-time, and the orbits in the original \(t\)-time are discussed in Section~\ref{sec:time-transform}.
As \(p_\theta,p_s\) are constant, we can treat the system as having one degree-of-freedom \(G(u, p_u; j, w)\)
with parameters \(p_\theta = j\) and \(p_s = w\).
In the following we restrict to 
\(w \ge 0\) and in Section~\ref{sec:discrete-syms} we will show that by reversibility we can recover \(w < 0\).

\subsection{Orbits in \((u,p_u)\) Phase Space}

The equations of motion for the system with Hamiltonian \(G\) are
\begin{align}
    \dot{u}
    &= 2(j+2p_u)\cos u,\\
    \dot{p}_u
    &=
    \frac{1}{2} (j+2p_u)^2\sin u - \frac{1}{4}V(u)\sec u \tan u - \frac{1}{4} V'(u) \sec u,
\end{align}
where the dot indicates the derivative with respect to time \(\tau\).
The momentum \(p_u\) is singular at \(u=\pm\pi/2\), which is the \(z\)-axis.
Nevertheless, the equations of motion are smooth when written in variables \((u,\dot{u})\).
When \(G=0\), the function \(V\) behaves like a Newtonian potential for coordinate \(u\).

\begin{proposition}
On \(\{ G=0 \}\), the Hamiltonian equations of motion imply 
\begin{equation}
    \label{eqn:acceleration}
    \ddot{u} = -V'(u)
\end{equation}
with smooth \(V(u)\). There exist real solutions for all \((j,w) \in \R^2\).
Equilibria occur iff \(V=V'=0\).
\end{proposition}

\begin{proof}
    The equations of motion can be reduced to the single second order equation
    \({\ddot{u} = -4G \sin u - V'}\).
    On \(G=0\) this gives the claimed result.
    The equations for \(\dot{u}\) and \(\ddot{u}\) imply that equilibria in configuration space (equivalently phase space) 
    occur when \(V=V'=0\).
%    The corresponding momentum is \(p_u=-j/2\).
%
    The set \(\{G=0\}\) is non-empty for all \(j,w\), 
    since there exists a point \(u_\star\in [-\pi/2,\pi/2]\) such that the potential is non-positive.
    When \(j\neq0\) we take \(u_\star\)  that solves \(w\cos u + j\sin u=0\) 
    so then \(V(u_\star) \leq 0\); 
    when \(j=0\) notice \(V(\pm\pi/2)=0\).
\end{proof}

\begin{figure}[htbp]
    \centering
    \begin{subfigure}[]{0.45\linewidth}
        \centering
        \includegraphics[width=\linewidth]{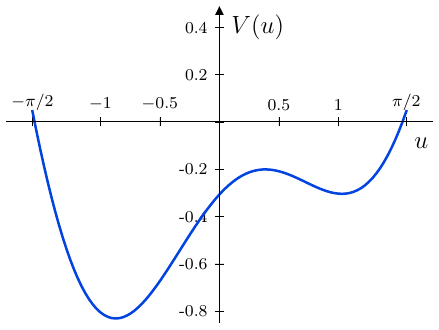}
        \caption{Type-i: \(j=0.15\), \(w=0.92\)}
    \end{subfigure}
    \hfill
    \begin{subfigure}[]{0.45\linewidth}
        \centering
        \includegraphics[width=\linewidth]{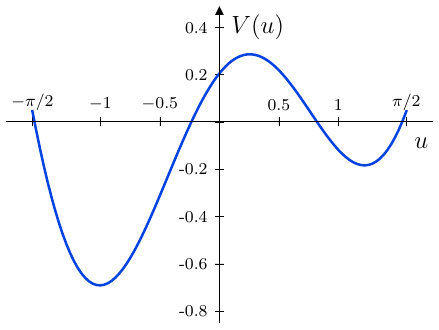}
        \caption{Type-ii: \(j=0.15\), \(w=1.05\)}
    \end{subfigure}
    \caption{Plot of potential \(V(u;j,w)\).}
    \label{fig:potential}
\end{figure}

\vspace{0.5em}

The orbits of \(G=0\) are described by the energy level set
\begin{equation}
    \label{eqn:u-orbit}
    \frac{1}{2} \dot{u}^2 + V(u;j,w) = 0,
\end{equation}
depending on parameters \((j,w)\in\R^2\).
Since \(V(\pm {\pi}/{2})=2j^2\), the orbits are contained in the interval \([-\pi/2, \pi/2]\), and form closed loops in \((u,\dot{u})\).
Due to centrifugal repulsion, orbits in the original system intersect with the \(z\)-axis (\(u=\pm\pi/2\)), away from the origin, only when \(j=0\).

\begin{figure}[htb]
    \centering
    \hfill
    \begin{subfigure}[]{0.325\linewidth}
        \centering
        \includegraphics[width=\linewidth]{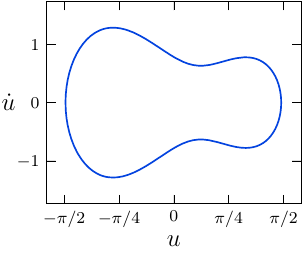}
        \caption{Type-i: \(j=0.15\), \(w=0.92\)
        }
    \end{subfigure}
    \hfill
    \begin{subfigure}[]{0.325\linewidth}
        \centering
        \includegraphics[width=\linewidth]{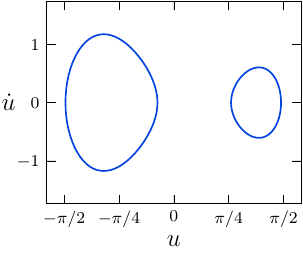}
        \caption{Type-ii: \(j=0.15\), \(w=1.05\)}
    \end{subfigure}
    \hfill
    \phantom{}\\
    \vspace{1.5em}
    \begin{subfigure}[]{0.32\linewidth}
        \centering
        \includegraphics[width=\linewidth]{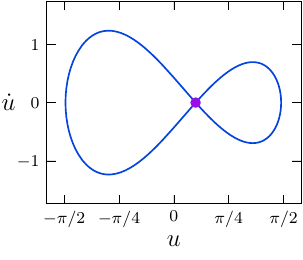}
        \caption{Hyperbolic: \\
        \(j=0.15\), \(w\approx0.9767\)\\}
    \end{subfigure}
    \hfill
    \begin{subfigure}[]{0.32\linewidth}
        \centering
        \includegraphics[width=\linewidth]{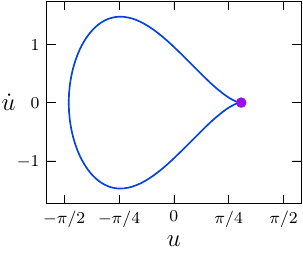}
        \caption{Parabolic: \\
        \(j\approx0.3102\), \(w\approx0.8774\)\\}
    \end{subfigure}
    \hfill
    \begin{subfigure}[]{0.32\linewidth}
        \centering
        \includegraphics[width=\linewidth]{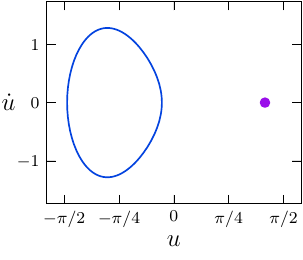}
        \caption{Elliptic: \\
        \(j\approx0.2453\), \(w=1.05\)\\}
    \end{subfigure}
    \caption{
    Plots of the five types of orbits of \(G=0\) in \((u,\dot{u})\) space.
    Purple dots are equilibria.
    The hyperbolic case has three orbits: a left separatrix, right separatrix, and the equilibrium.
    The elliptic case is a disconnected locus: an equilibrium and a left or right orbit.
    The parabolic case is the hyperbolic case with one orbit contracted.
    }
    \label{fig:u-dotu-orbits}
\end{figure}

\subsection{Bifurcation Diagram}

\label{sec:classification-of-orbits}

The level sets of \(G=0\) depending on \(j,w\) fall into two typical and three special cases, 
 see Figure~\ref{fig:u-dotu-orbits}.
\begin{itemize}%[leftmargin=0.25in]
    \setlength{\itemsep}{0em}%${-0.3em}
    \item \emph{Type-i} region: each level set  consists of one smooth orbit.
    \item \emph{Type-ii} region: each level set consists of two disjoint smooth orbits, which we call \emph{left} \& \emph{right} orbits.
    \item The line of critical values occurs when \(V\) has a double zero.
    The equilibrium in each level set is unique and either \emph{hyperbolic}, \emph{elliptic}, or \emph{parabolic}.
\end{itemize}

\begin{figure}[h!] %[htbp]
    \centering
    \includegraphics[width=0.5\linewidth]{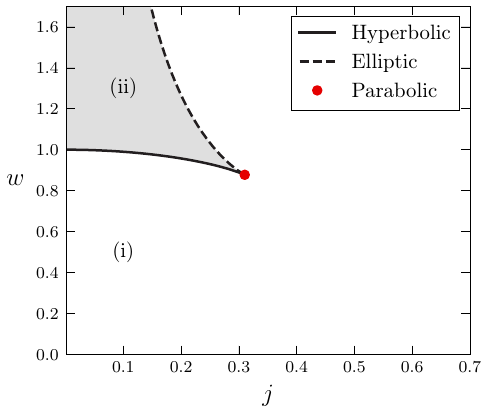}
    \caption{
    Bifurcation diagram in first quadrant of \(jw\)-parameter space.
    This consists of a line of hyperbolic orbits between two cuspidal points, and a line of elliptic orbits that stretches off to infinity and limits to \(j\to0\).
    The cusps are at \(j_c^4 = 1/108\) and \(w_c^4 = 16/27\).
    The white region is type-i and the grey region is type-ii.
    }
    \label{fig:discriminant}
\end{figure}

These cases come from the energy equation 
\(\frac{1}{2} \dot{u}^2 + V=0\).
Using this, the level sets can be classified by the zeros of the potential \(V\).
To identify the zeros, we work with variables \((z,\dot{z})\) given by the smooth coordinate transformation \(z=\tan(u/2)\).
In \(z\), the energy equation becomes the algebraic equation
\begin{equation} \label{eqn:energy_P}
    \dot{z}^2=P(z),
\end{equation}
where \(P(z)\) is the quartic polynomial
\begin{equation} \label{eqn:P}
    P(z) = 1 - z^4 - \left(wz^2-2jz-w\right)^2.
\end{equation}
As the transformation is smooth, the orbit types in \((u,\dot u)\) and \((z,\dot{z})\) correspond,
%and the multiplicities of zeros of \(V\) and \(P\) are the same.
and the multiplicities of corresponding zeros of \(V\) and \(P\) agree.
Thus, the level sets are determined by the real zeros of the quartic.
The discriminant \(\Delta\) of the quartic \(P\) is
\begin{equation}
    \label{eqn:disciminant}
    \Delta = -256 \left(16j^{2}\left(j^{2}+w^{2}\right)^{3}
    -(j^2+w^2)^2 + 9j^4 - 18j^2w^2 + 1\right),
\end{equation}
which vanishes when \(P\) has a double zero.
Equilibria therefore occur when \(\Delta=0\), since they correspond to double zeros.
The locus \(\{\Delta=0\}\) is illustrated in Figure~\ref{fig:discriminant} and a parametrisation is given in Theorem~\ref{thm:bifurcation}.

\begin{theorem}
    \label{thm:bifurcation}
    For each \(j,w\), the level set \(G=0\) is either type-i (\(\Delta<0)\), type-ii \((\Delta>0)\), or has a unique equilibrium \((\Delta=0)\).
    The locus of critical values \(\{\Delta=0\}\subset\R^2\) partitions \(jw\)-parameter space into contiguous type-i and ii regions,
    and in the quadrants with \(w > 0\) the curve is
    \begin{equation}
        \label{eqn:param}
        2j = \sin\alpha \sqrt{\cos\alpha}
        \qquad\text{and}\qquad
        2w = \left(1+\cos^2\alpha\right) \sqrt{\sec\alpha}\,,
    \end{equation}
    where the parameter \(\alpha\in(-\pi/2,\pi/2)\) is the double zero of \(V(u)\).
    The equilibrium is parabolic at the cusps
    \(\tan^2\alpha_c = 2\).
    The cusps separates the curve into lines of hyperbolic and elliptic equilibria. 
\end{theorem}

\begin{proof}
Since the quartic \(P\) has real coefficients, the discriminant \(\Delta<0\) implies two simple real zeros (type-i region), and \(\Delta>0\) implies four simple real zeros (type-ii region).
As the level sets of \(G=0\) are all non-empty,  the type-i and ii regions are separated by \(\{\Delta=0\}\).
%
%, and the zeros of \(V(u)\), and their multiplicities coincide with \(P(\tan(u/2))\).
%
%On each level set, 
For each \(j,w\) there exists a point \(x_\star\in[-1,1]\) with \(P(x_\star)>0\), and so the quartic \(P\) has at least one simple real zero.
Hence, the equilibrium is unique.
%Concavity of \(P\) implies that the equilibrium is either elliptic, hyperbolic, or parabolic.

%The parametrisation~\eqref{eqn:param} satisfies \(\Delta = 0\) for all values of the parameter \(\alpha\), and

The curve \(\Delta=0\) is genus zero and so admits a rational parametrisation, and 
a procedure to compute it is the following.
Suppose \(P\) has a double zero \(a\),
then
\(
P(z) = -(1+w^2)(z-a)^2(z^2+2bz+c)
\), where \(b,c\) are coefficients.
Comparing coefficients with Equation~\eqref{eqn:P} forms a set of simultaneous equations in \(a,b,c,j,w\).
Then \(b,c\) can be eliminated to find \(j,w\) in terms of \(a\).
Finally,
the transformation \(a=\tan(\alpha/2)\) gives the result.
The parametrisation~\eqref{eqn:param} satisfies \(\Delta = 0\) for all \(\alpha\).
%\alpha = 2\arctan a\) 
%The zero \(\alpha\) solves
%\begin{equation}
%    \tan^2\alpha - (w/j)\tan\alpha+2=0,
%\end{equation}
%which implies \(\alpha\in(-\pi/2,\pi/2)\).

%OR
%The parametrisation~\eqref{eqn:param} satisfies \(\Delta = 0\) for all values of the parameter \(\alpha\), and hence describes the locus curve.

To determine the type of equilibrium along the zero discriminant curve, we check the concavity of \(V\) at \(\alpha\).
The equilibrium \(\alpha\) is hyperbolic if it is a local maximum of \(V\), elliptic if a minimum of \(V\), else parabolic if a horizontal inflection point of \(V\).
%If we evaluate \(\partial^2_uV\) at \(\alpha\), t
We find
\begin{equation}
    %\partial_u^2V(\alpha) 
    V''(\alpha) = \left(\tan^2\alpha-2\right)\cos\alpha.
\end{equation}
Hence,
the parabolic case is at the zeros \(\tan^2\alpha_c = 2\).
The curve then consists of a hyperbolic segment \(-\alpha_c <\alpha_h < \alpha_c\) and two elliptic lines \(\alpha_c^2 <\alpha_e^2 < \pi^2/4\),
and the cusp points are
\(j_c^4=1/108\) and \(w_c^4=16/27\).
\end{proof}

%Substituting the parametrisation into the polynomial \(P\), we can find \(b\) and \(c\) in terms of \(a=\tan(\alpha/2)\).
%Using our parametrisation, we can solve for the two other zeros of \(P\).
%By factorising out \((z-a)^2\) from \(P\), we can express them in terms of \(a=\tan(\alpha/2)\).

We identify the two remaining zeros \(\beta_\pm\) of \(V(u)\) in the case \(\Delta=0\) and parametrise these by \(\alpha\).
To do so, substitute the parametrisation of \(j,w\) into \(P\), factorise out \((z-a)^2\), and solve for the roots of the quadratic in \(z\).
Then, transforming back to \(u\), 
%the two zeros as functions of the zero \(\alpha\).
\begin{equation}
    \label{eqn:other-zeros-of-V}
    \sin\beta_\pm = \frac{-\sin^5\alpha \pm 2\sqrt{2}\cos^2\alpha (4-\sin^2\alpha)\sqrt{2-\sin^2\alpha}}{(4-3\sin^2\alpha)^2}.
\end{equation}
These two zeros will be important when we discuss the global topology of the bifurcation diagram in Section~\ref{sec:monodromy}.

\subsection{Period and Action Integrals}

In \(\tau\)-time, almost every orbit of the reduced 1-dof system is periodic, 
and we denote this period by \(T\).

\begin{proposition}
    \label{prop:period}
    The \(\tau\)-time period \(T(j,w)\)
    of an orbit in the reduced system
     is a complete elliptic integral on the elliptic curve
    \begin{equation}
        \Gamma \defeq \left\{(z,y) \in \C^2 \mid y^2=P(z)\right\},
    \end{equation}
    where the polynomial \(P\) is defined in Equation~\eqref{eqn:P}.
    The period is
    \begin{equation}
        T = \oint_\gamma \frac{\intd z}{y}
    \end{equation}
    where the contour \(\gamma\) is the real cycle of \(\Gamma\).
    In the type-ii region, the periods of the left and right orbits are equal.
\end{proposition}

\begin{proof}
The period \(T\)
is computed by integrating 
\(dt = \tfrac{dt}{dz} \, dz = \dot z^{-1} dz\) along the orbit.
The energy equation 
\(\dot{z}^2 = P(z)\)
then gives the result. 
A closed orbit in \((z, \dot z)\) is a real cycle on \(\Gamma\).
%In the type-ii region, there are two disjoint real components of \(\Gamma\).
%
In the type-ii region, the two disjoint orbits are homologous on \(\Gamma\),
and as the differential is holomorphic, the corresponding two integrals are equal.
\end{proof}

We also construct action integrals.
The \((u,p_u)\)-dof is compact whenever \(j\neq0\), and 
\(
    {I = \frac{1}{2\pi}\oint p_u \intd u}
\).
%Meaning, there is one cycle in the type-i region, and two disjoint cycles in the type-ii region.
In the type-ii region, the left and right orbits have distinct action integrals.
%Denote by \(\Gamma(\R)\) the elliptic curve over \(\R\).

\begin{proposition}
\label{prop:action-integral}
The action integral \(I\) 
is a complete elliptic integral 
on the elliptic curve \(\Gamma\),
% When \(j\neq0\), the action is
given by
\begin{equation}
    I = \frac{1}{2\pi} \oint_\gamma \frac{y}{1-z^4} \, \intd z,
\end{equation}
where the contour \(\gamma\) is the cycle on a component of the real part of \(\Gamma\).
\end{proposition}

\begin{proof}
The orbits in \((u,p_u)\) phase space are contractible,
%\footnote{not contractible when \(j=0\)}, 
and so the action integral is
\(
I = \frac{1}{2\pi} \oint p_u \intd u 
= \frac{1}{4\pi} \oint (j+2p_u) \intd u
= \frac{1}{8\pi} \oint \dot{u} \sec u\, \intd u
\).
Transforming the differential by \(z = \tan (u/2)\) gives
\begin{equation}
\dot{u} \sec u \intd u = \frac{4\dot{z}}{1-z^4}\, \intd z,
\end{equation}
and the result follows.
%The residues from poles are non-zero and so the integral is of 3rd-kind.
%(see proposition~\ref{prop:left-right-integral-identity}) 
\end{proof}

\section{Reconstruction to 3 degrees of freedom}

\label{sec:reconstruction}

So far we have considered the reduced 1-degree-of-freedom system in \((u,\dot{u})\).
In this section, we reconstruct the orbits of \(H=0\), up to collision, in total phase space \(T^*\HG\).
Here we treat 
\(G = \exp(2s) H\) as a function on phase space \(T^*\HG\).
For some initial condition \((q,p)\in T^*\HG\),
let \(j=J(q,p)\) and \(w=W(q,p)\).
The equations of motion for the two remaining coordinates on \(\{G=0\}\) are
\begin{align}
    \label{eqn:theta-eom}
    \dot{\theta} &= 
    (j+2p_u)\cos u
    + (w\cos u+j\sin u)\tan u, \\
    \dot{s} &= w\cos u+j\sin u.
\end{align}
In \(\tau\) time the Hamiltonian vector field of  \(G\) in Cartesian coordinates is complete.

%Although \(\theta\) is discontinuous along the \(z\)-axis in \(T^*\HG\) (i.e.\ when \(j=0\)),
%\(G\) generates complete Hamiltonian vector fields in Cartesian coordinates.

%\paragraph{Relative Equilibria.}
We now illustrate the reconstruction procedure by 
considering equilibria in the reduced 1-dof system.
These become relative equilibria in the original 3-dof system.
At an equilibrium \((u, p_u) = (\alpha, -j/2)\)
the velocities 
when \(w>0\) are
%of the two remaining coordinates are
\begin{equation}
\label{eqn:dts}
    \dot{\theta}
    =   \sin\alpha\sqrt{\sec\alpha}
    \qquad \text{and} \qquad 
    \dot{s}
    =  \sqrt{ \cos \alpha },
\end{equation}
and these are constant.
The solution curve is an orbit of the group action 
\(\Phi_J^\theta \circ \Phi_W^s\) where \((\theta,s) \in S^1\times \R\).
In configuration space this is a curve on a paraboloid
that spirals away from (or into when \(w<0\)) collision at the origin.
The paraboloid flattens out to a punctured plane when \(\alpha=0\).
The paraboloid is the cylinder \(S^1\times \R\) in phase space projected into configuration space.
This picture extends to the entire reconstructed system;
the topology is the product of the reduced system and the cylinder.

\subsection{Critical Values}

%Note, the level sets \(\{ H = 0 \}\) and \(\{ G = 0 \}\) are the same.

The bifurcation diagram from Section~\ref{sec:classification-of-orbits}, 
corresponding to equilibria \(V=V'=0\),
can also  be interpreted as the bifurcation diagram of the energy-momentum map \((G,J,W)\) on the level \(G=0\).
To help determine the critical values and fibres of the momentum map we have the following result.

\begin{lemma}
    The integrals \(J\) and \(W\) are independent on the set \(\{H=0\}\).
    The group action \(\Phi_J^\theta \circ \Phi_W^s\), with \((
    \theta,s)\in S^1\times\R\), acts faithfully on \(\{H=0\}\).
    \label{lem:indep-J-W}
\end{lemma}
\begin{proof}
%First we show that $J$ and $W$ are independent on $\{ G = 0\}$.
    The integrals are dependent iff the gradients 
    \(\nabla J\) and \(\nabla W\) are linearly dependent. 
    Consider \(a\nabla J + b\nabla W=0\).
    This implies the matrix equations
    \(
        A
        \left[\begin{smallmatrix}
            x\\y
        \end{smallmatrix}\right]
        =0
    \)
    and
    \(
        A^T
        \left[\begin{smallmatrix}
            p_x\\p_y
        \end{smallmatrix}\right]
        =0
    \), where
    \(
    A
    =
    \left[\begin{smallmatrix}
            b & -a\\
            a & b
        \end{smallmatrix}\right]
    \),
    which is invertible when at least one coefficient \(a,b\) is non-zero.
    Hence, linear dependence can only occur if \(x = y = p_x = p_y = 0\).
    Substituting this condition into the Hamiltonian gives 
    \(H = -1/(8 |z|)\), which is non-zero.
    Thus when \(H = 0 \), the gradients are independent.
    % the group actions are faithful on this set.
\end{proof}

Although, the integrals \(J\) and \(W\) are independent everywhere when \(H=0\), 
the triple of functions \((G, J, W)\) has critical points on the set \(\{G = 0\}\).

\begin{proposition}
\label{prop:crtical values}
The set of critical values of the energy momentum map 
\((G, J, W)\) on the level set \(\{ G = 0 \}\) is
the discriminant locus \(\{\Delta = 0\}\).
\end{proposition}
\begin{proof}
By Lemma~\ref{lem:indep-J-W}, the rank of the energy-momentum map can only drop if 
\(\nabla G = a \nabla J + b \nabla W\). 
The coefficients \(a,b\) can be determined by expressing \(\nabla G\) in the coordinates \((u,\theta,s,p_u,p_\theta,p_s)\), and  
Hamilton's equations imply that these are the velocities 
\(a=\dot{\theta}\) and \(b=\dot{s}\).
Linear dependence also requires  \(\dot{u}\) and \(\dot{p}_u\) to vanish---that is the system is at relative equilibrium.

Using \(G=0\), the reduced 1-dof system has an equilibrium point when \(V = V' = 0\). 
Hence, a critical point of the momentum map corresponds to an equilibrium point in the reduced system, 
and so the bifurcation diagram is the same. 
\end{proof}

Consequently on \(\{G=0\}\), the gradients of \(G,J,W\) are linearly independent almost everywhere, i.e.~functionally independent, and the system is Liouville integrable.
%on \(\{G=0\}\). 
The system \((H, J, W)\) is also Liouville integrable, but the flow of \(H\) is not complete and collision occurs at finite \(t\)-time.

%Equivalently, Proposition~\ref{prop:crtical values} states that the gradients \(\nabla J\) and \(\nabla W \) are \emph{dependent} when projected to the tangent space of \(\{H=0\}\).

%Thus, the equilibrium points of the reduced system correspond to critical points of the energy momentum map

\subsection{Fibres}

\label{sec:fibres}

We determine the fibres of the energy-momentum map \((G,J,W)\) in phase space \(T^*\HG\) on $\{ G = 0 \}$.
%
%As \(J,W,H\) are functionally independent on \(\{H=0\}\) the system is Liouville integrable.
%
At regular values, the Liouville--Arnold theorem 
implies the fibres are topologically cylinders.
However, the theorem fails at critical values.
Instead, we use the group action \(\Phi_J^\theta\circ\Phi_W^s\) to determine the fibres of \((G,J,W)\) on \(\{ G = 0 \}\). 

As the group action is faithful, the fibres can be found by applying the action to every point in the orbits of the reduced system.
Acting on a point in \(\{G=0\}\), the action \(\Phi_J^\theta\circ\Phi_W^s\) generates the cylinder \(S^1\times\R\) in phase space \(T^*\HG\).
Hence the fibres are topologically the Cartesian product of the cylinder \(S^1\times \R\) and the reduced 1-dof system level sets.
On the elliptic line in the bifurcation diagram, the fibre is topologically the disjoint union of a cylinder $S^1 \times \R$ and the cylinder \(S^1\times S^1\times \R\) in phase space.
On the hyperbolic line,  the fibre is the Cartesian product of the cylinder \(S^1 \times \R\) and the separatrix, which is a figure-eight. 
At a parabolic point, the 1-dof level set
can be considered as a figure-eight with one lobe contracted to a point. 
%
%
%For periodic orbits in \((u, \dot{u})\), 
At regular values, the connected components of the fibres are topologically the cylinder \(S^1 \times S^1 \times \R\).
This is one and two cylinders in the type-i and type-ii regions, respectively.

Note the fibres do not contain the origin.
In the limit towards collision, the \(S^1\) component 
generated by \(\Phi_J^\theta\) 
limits to a point in configuration space (the collision), whereas in momentum space it limits to a circle with infinite radius.

\subsection{Discrete Symmetries}

\label{sec:discrete-syms}

Consider the symplectic map \(\mathcal{S}_x\) that flips the signs of all variables except \(x\) and \(p_x\), similarly for \(\mathcal{S}_y\) and \(\mathcal{S}_z\). 
These, together with the identity map, form the Klein four-group and leave the Hamiltonian \(H\) invariant.
Time reversal is the anti-symplectic map \(\mathcal{R}\) that flips the signs of all momenta, and is a symmetry of the Hamiltonian.
%when \(H=0\)\footnote{Q: is it a symmetry when \(H\neq0\)?}.
All \(\mathcal{S}_x,\mathcal{S}_y,\mathcal{S}_z\) leave \(W\) invariant. 
\(\mathcal{S}_x\) and \(\mathcal{S}_y\) flip the sign of \(J\). 
The time reversor \(\mathcal{R}\) flips the signs of both \(J\) and \(W\).

Since \(\mathcal{S}_x\) (or \(\mathcal{S}_y\)) fixes \(W\) but flips \(J\), we can restrict to non-negative \(J\). 
Since \(\mathcal{R}\mathcal{S}_x\) (or \(\mathcal{R}\mathcal{S}_y\)) flips \(W\) but fixes \(J\), we can also restrict to non-negative \(W\).
Using this we determine the discrete symmetries of the orbits in the four quadrants of \((J,W)\).
Consider the variables \((s,\theta,u,W,J,p_u)\), then the maps \(\mathcal{S}_x\) (or \(\mathcal{S}_y\)) and \(\mathcal{R}\mathcal{S}_x\) (or \(\mathcal{R}\mathcal{S}_y\)) map
\begin{align}
    \mathcal{S}_x:&
    J\mapsto -J,\;u\mapsto-u,\;p_u\mapsto-p_u,\;\theta\mapsto-\theta,\\
    \mathcal{R}\mathcal{S}_x:&
    W\mapsto -W,\;u\mapsto-u,\;\theta\mapsto-\theta,
\end{align}
with all other variables invariant.
Hence, 
%in the reduced system, 
left orbits map into right orbits and vice versa under the actions \(w\mapsto-w\) and \(j\mapsto-j\).
In total phase space, 
time reversal means the action \(w\mapsto-w\) maps spiralling-in orbits to spiralling-out orbits, and vice versa. 

In particular \( w \mapsto -w \) flips the sign of \eqref{eqn:dts}.

\subsection{Rotation and Dilation Numbers}

%
%\footnote{
%Q: explain how to compute / find \(L\)?
%}

Given an orbit in the reduced system \((u,\dot{u})\), we can lift it to an orbit in total phase space \(T^*\HG\),
and reconstruct the corresponding solution curve of \(H=0\).
Denote by \(L\) the lift map from base space \((u, \dot{u})\) to a point in the preimage \(\{ G = 0 \} \subset T^* \HG\). 
%
%Let the 1-dof orbit be \((u(\tau), \dot{u}(\tau))\)
Then the reconstructed orbit \(\gamma:\R \to T^*\HG\) is 
\begin{equation}
    \label{eqn:reconstruction}
    \gamma(\tau) = \Phi_W^{s(\tau)} \circ \Phi_J^{\theta(\tau)} \circ L ( u(\tau), \dot{u}(\tau) ) \,.
\end{equation}
where \(s(\tau)\), \(\theta(\tau)\) are the solutions of \eqref{eqn:theta-eom}.
%When \(j=0\), \(\theta(\tau)\) can be found by solving the equations of motion of \(G\) expressed in Cartesian coordinates 
%
Note that when \(j=0\), the orbit typically crosses the \(z\)-axis, where \(\theta\) has a coordinate singularity.
In the lift we use \((u, \dot u)\) instead of \((u, p_u)\) as the latter is singular at \(u = \pm \pi/2\).
The orbit decomposes into symmetry flow maps as a consequence of the symmetries.
%\(L\) can be computed by symmetry reduction 

%[
%\color{blue}
%todo: remark that the coordinate \(\theta\) is singular along the \(z\)-axis.
%So then, even though the reconstruction formula, Equation~\eqref{eqn:reconstruction}, is correct,
%integrating \(\dot{\theta}\) does not give the `correct' solution curve for \(\theta(\tau)\).  
%It should be that \(\theta\) can be discontinuous, whereas the ODE is necessarily smooth.
%One `hack' is to add \(\pi\) to \(\theta\) every time \(u=\pm\pi/2\) --- this discontinuity is the (numerical) behaviour as \(j\to0\).
%\color{black}
%]

%\footnote{
%Q: So what is the necessary structure that allows this decomposition to be possible?
%The key idea is that we can foliate phase space into a family of curves using the symmetry maps \(\Phi_J\) and \(\Phi_W\).  The lift map takes us from the reduced system 1dof to one of these curves in \(T^*\HG\).}

%\footnote{
%Idea is that we have symmetries of the system, construct new coordinates such that the generators are momenta, the flow maps are faithful, and then we just have to lift from \(u\) to \((x,y,z)\).
%}

Periodicity in the reduced phase space gives a simple way to understand the orbits in full phase space \(T^*\HG\).
Whenever the base coordinate \(u\) is periodic, we can define a \emph{rotation number} \(R\) and \emph{dilation number} \(D\).
They give the net change of \(\theta \in S^1\) and \(s\in\R\) over one period in the reduced phase space, normalised by \(2\pi\):
\begin{equation}
    R(j,w) = \frac{\Delta \theta}{2\pi}
    \qquad \text{and}\qquad
    D(j,w) = \frac{\Delta s}{2\pi}\,.
\end{equation}

\begin{theorem}
    \label{thm:rot-nums}
    The rotation number \(R(j,w)\) and dilation number \(D(j,w)\) are complete elliptic integrals of the 3rd-kind on the elliptic curve \(\Gamma\) (defined in Proposition~\ref{prop:period}).
\begin{equation}
    R = \frac{1}{\pi}\oint_\gamma \frac{w(1-z^2)z+2jz^2}{1-z^4} \frac{\intd z}{y},
\end{equation}
\begin{equation}
    D = \frac{1}{2\pi}\oint_\gamma \frac{w(1-z^2)+2jz}{1+z^2} \frac{\intd z}{y},
\end{equation}
where the contour \(\gamma\) is the cycle on a component of the real part of \(\Gamma\).
In the type-ii region, the rotation numbers of left and right orbits are distinct, and we denote these by \(R^L\) and \(R^R\).
\end{theorem}

\begin{proof}

We compute the rotation and dilation numbers by integrating the coordinate derivatives over one period in the base space \((u,\dot{u})\).
The ratio of velocities is
\begin{equation}
    \frac{ds}{du} = \frac{p_s\cos u + p_\theta \sin u}{2(p_\theta+2p_u)\cos u}
    \qquad
    \text{and}
    \qquad
    \frac{d\theta}{du} = \frac{(p_s\cos u + p_\theta \sin u)\tan u}{2(p_\theta+2p_u)\cos u}
    +
    \frac{1}{2},
\end{equation}
and this is independent of the time parametrisation.
After one period, the coordinates \(s\) and \(\theta\) change by 
\begin{equation}
    \Delta s = \oint(w \cos u + j \sin u)\,
    \frac{\intd u}{\dot{u}}
\qquad\text{and}\qquad
    \Delta \theta = \oint(w\cos u+j\sin u)\tan u\
    \frac{\intd u}{\dot{u}},
\end{equation}
where the contour is an orbit in \((u,\dot{u})\).
This can be transformed into rational form by the smooth transformation \(z = \tan(u/2)\), and the differentials satisfy
\(\intd u/\dot{u} = \intd z/\dot{z}\).
The energy equation \(\dot{z}^2=P(z)\) then gives the result. The integrals are of third kind because the residues of the poles are non-vanishing.
\end{proof}

%Recall that orbits satisfy the energy equation \(\dot{x}^2=P(x)\).
%The integrals are then closed contour integrals on the real elliptic curve \(y^2=P(x)\).
%As the differential 1-form of the integral is meromorphic, the integrals can be upgraded to integrals on the elliptic curve \(\Gamma\).
%The contour \(\gamma\) is homologous to a clockwise oriented cycle on the real part of \(\Gamma\).

The rotation number and dilation number integrals above coincide with the usual formulation of being derivatives of the action integral, that is \(R = \partial_jI\) and \(D = \partial_w I\).

\begin{figure}[htb]
    \centering
    \begin{subfigure}[]{0.49\linewidth}
        \centering
        \includegraphics[width=\textwidth]{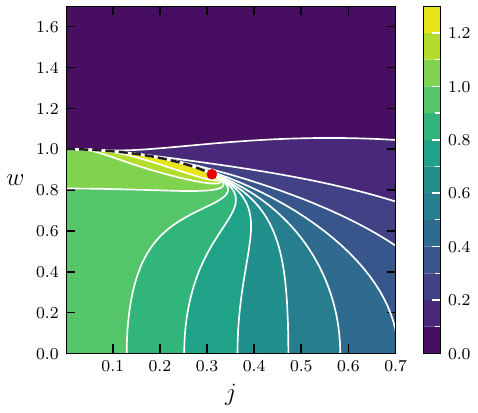}
        \caption{Left Rotation Number \(R^L(j,w)\)}
        \label{fig:rotation-number}
    \end{subfigure}
    \hfill
    \begin{subfigure}[]{0.49\linewidth}
        \centering
        \includegraphics[width=\textwidth]{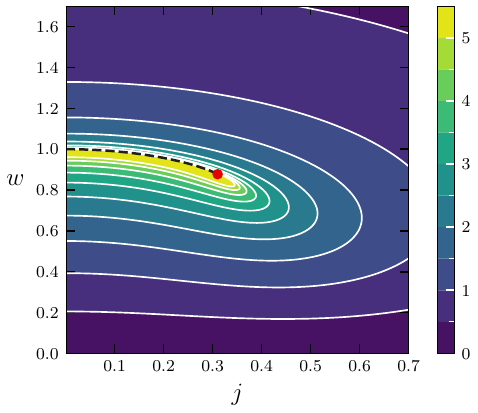}
        \caption{Dilation number \(2\pi D(j,w)\)}
        \label{fig:dilation-number}
    \end{subfigure}
    \caption{Contour plot of rotation and dilation numbers in first quadrant.
    Black line indicates line of hyperbolic critical points;
    numerically the functions logarithmically diverge at this line.
    The red dot indicates the cuspidal point in the line of critical values.
    }
\end{figure}

\subsection{Properties of the Rotation and Dilation Numbers}

\label{sec:rotnums-analytic-props}

\noindent
The rotation and dilation numbers are illustrated in Figures~\ref{fig:rotation-number} and~\ref{fig:dilation-number}, respectively.
The remaining quadrants are related to the first quadrant by Proposition~\ref{prop:symmetry-relations}.
We only plot the left integrals as, in the type-ii region, the left and right rotation numbers are equal modulo one (Proposition~\ref{prop:left-right-integral-identity}).
It can be shown that the integrals in the type-i region vanish at infinite \(j,w\), and that the limit of the rotation number \(R\) as \(j\to0\) is zero mod 1.
The rotation number, dilation number, and period
are analytic in the type-i and type-ii regions.
They are singular along the hyperbolic line in the bifurcation diagram, whereas
they are finite and smooth along and across the elliptic line.

%Although the integrals are singular along \(j=0\), this is an artefact of the choice of coordinates \((s,\theta,u)\).
%In fact, the action integrals and rotation numbers are analytic functions and can be locally glued together along their discontinuities.

%inherit the same complex analytic structure as \(I\)
%
%It is relatively easy to show that along the elliptic line the functions \(R\), \(D\), and \(T\) are rational functions, and are finite for both the left and right orbits.

%poles originating from the coordinate singularity in \(\theta\).
%In section~\ref{sec:asymp-behav}, we compute the limits of \(R,D\) as \(j\to0\) and show that they vanish 

From numerics, we have strong evidence that \(D(j,w)=0\) iff \(w=0\).
And so we expect periodic orbits to occur only when \(W=0\).
\begin{conjecture}
    \label{conjecture-dilnum-zeros}
    For positive 
    %and finite 
    \(j,w\), the rotation and dilation numbers \(R\) and \(D\) are positive.
\end{conjecture}
A direct calculation shows \(D(j,0)=0\) and \(D(0,w)\neq0\) for \(w>0\).
The remaining quadrants are related by the following discrete symmetries of the dilation number.

Let \(I^L,I^R\) be the integrals of left and right orbits in the type-ii region.

\begin{proposition}
    \label{prop:discrete-symmetries}
    The action integral has the discrete symmetries
\(
        %\label{eqn:discrete-action-syms}
        I^R(-j,w)=I^R(j,-w) = I^L(j,w)
\).
Thus the rotation and dilation numbers have the discrete symmetries
\begin{align}
    R^L(-j,w) &= -R^R(j,w),\\[0.2em]
    R^L(j,-w) &= +R^R(j,w),\\[0.2em]
    D^L(-j,w) &= +D^R(j,w),\\[0.2em]
    D^L(j,-w) &= -D^R(j,w).
\end{align}
    In the type-i region the symmetries hold if we drop the left-right indices.
    \label{prop:symmetry-relations}
\end{proposition}

\begin{proof}
The discrete symmetries of the Hamiltonian (Section~\ref{sec:discrete-syms}) means that \(j\mapsto-j\) and \(w\mapsto-w\) correspond to the action \(u\mapsto-u\).
This maps left orbits into right orbits and vice versa.
%This immediately implies Equation~\eqref{eqn:discrete-action-syms}.
This implies the action integral discrete symmetries.
Differentiating \(I\) with respect to \(j\) and \(w\) gives the discrete symmetries of \(R\) and \(D\).
\end{proof}

\begin{proposition}
    \label{prop:left-right-integral-identity}
    Let \(j\neq0\).
    In the type-ii region, the action integrals of the left and right orbits satisfy
    \(
        I^L(j,w)-I^R(j,w) = j\sign(w)
    \).
    Thus, the rotation and dilation numbers satisfy
    %in the type-ii region satisfy
    \begin{equation}
    \label{eqn:left-right-rotnums}
    R^R(j,w)-R^L(j,w) = \sign(w)
    \qquad \text{and}\qquad
    D^L(j,w) = D^R(j,w).
\end{equation}
\end{proposition}

\begin{proof}
The proof is an application of residue calculus.
The action \(I=\oint\omega\) is an integral of a meromorphic 1-form \(\omega\) on the torus \(\Gamma\), and so we can deform the right integral contour \(\gamma^R\) into the left contour \(\gamma^L\).
In doing so, we pick up residue contributions.
The eight poles of \(\omega\) are at \(p=\pm1,\pm i\) on each branch. 
There are no poles at infinity.
%--- this can be verified by the transition map \(z=1/t\) to a chart at infinity.
%, or Cauchy's argument principle.

For \(j\neq0\), 
the contours satisfy the homology condition
\(\gamma_R \sim \gamma_L - \sum_p\gamma_p\), where \(\gamma_p\) is a counter-clockwise contour enclosing pole \(p\) of \(\omega\) on the positive branch of \(\Gamma\).
Then, an application of the residue theorem gives
\begin{align}
    I^R-I^L
    &=
    \frac{1}{2\pi} \sum_{p}\oint_{\gamma_p} \frac{y}{z^4-1}\intd z\\
    &=
    \frac{i}{4}y_+(1) - \frac{i}{4}y_+(-1)
    - \frac{1}{4}y_+(i) + \frac{1}{4}y_+(-i),
\end{align}
where \(y_+\) is the positive branch of \(y^2=P(z)\).
Evaluated at the poles, \(y^2(\pm1)=-4j^2\) and \(y^2(\pm i) = 4(j\mp iw)^2\).
%For our choice of branch cuts, it must be that \(y(-i) = -\overline{y(i)}\).
%
It is tempting to simply square-root the evaluations, but the branch structure of the Riemann surface means that this is too naive.

On elliptic curves with real branch points \(d<c<b<a\), the algebraic function \(y\) is anti-Schwarz symmetric and satisfies
\(y_+(\bar{z}) = -\overline{y_+(z)}\).
The function \(y_+\) evaluates to the positive imaginary axis for real \(x<d\) or \(x>a\).
Then, continuity implies that \(y_+\) evaluates to the 3rd or 4th complex quadrants for points along the imaginary axis.
Hence, 
\(y_+(\pm1) = 2i\abs{j}\) and
\(y_+(\pm i) = \pm2(j\mp iw)\sign(w)\).
Substituting in, and differentiating, gives the claimed identities.
\end{proof}

\begin{figure}[htbp]
    \centering
    \includegraphics[width=0.5\linewidth]{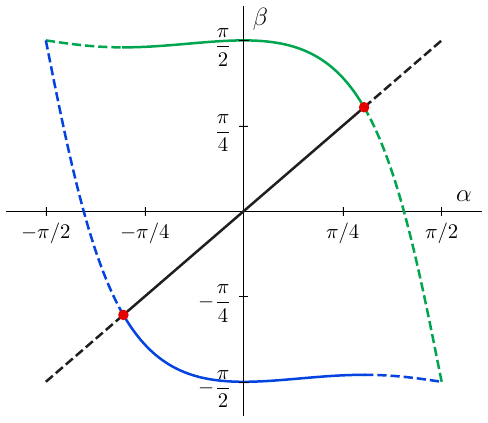}
    \caption{
    Plot of zeros of \(V\) along the line of critical values in the bifurcation diagram (see Figure~\ref{fig:discriminant}).  
    Horizontal axis is the double zero \(\alpha\in (-\pi/2,\pi/2)\) and vertical axis plots \(\alpha\) (black) and the simple zeros \(\beta_+\) (green) and \(\beta_-\) (blue).
    Dashed lines correspond to the elliptic case and solid lines correspond to the hyperbolic case. Red dots are the cuspidal points.
    The curves end at two double zeros at \(\alpha=\pm\pi/2\).
    }
    \label{fig:critical-zeros}
\end{figure}

\subsection{No Monodromy}

\label{sec:monodromy}

A global aspect of the bifurcation diagram is described in the following proposition, which uses the terminology \emph{flap} and \emph{pleat} from \cite{Efstathiou_2012}.
% An illustration of the two topologies is given in Figure 3 of their paper.

\begin{proposition}
    The hyperbolic line in the bifurcation diagram connecting the parabolic points at the cuspidal endpoints is the boundary of a pleat.
\end{proposition}
\begin{proof}
The topology of the bifurcation diagram is a pleat if the lobes of the separatrix that contracts at the two cuspidal endpoints of the hyperbolic line is different.
%
%
%To show that this is a pleat we need to show that cycle that contracts at the cuspidal endpoints is a different cycle at the two endpoints. 
%
%Using the rational parametrisation of the bifurcation diagram, it is possible to write down the other two zeros of \(V\) as functions of the zero \(\alpha\).
%
%
%
Recall from Theorem~\ref{thm:bifurcation}, that the bifurcation diagram can be parametrised in terms of the double zero \(\alpha\) of \(V\).
The remaining two zeros are given in Equation~\eqref{eqn:other-zeros-of-V} and  plotted in Figure~\ref{fig:critical-zeros}.
From the figure it is clear that as we approach the cusp \(\tan\alpha =+\sqrt{2}\), the right lobe contracts, whereas when we approach the cusp \(\tan\alpha=-\sqrt{2}\), the left lobe contracts.
\end{proof}

%

%The cuspidal points occur at \(\sin\alpha=\pm\sqrt{2/3}\), and the two other zeros are \(\sin\beta=\pm\sqrt{2/3}\) and \(\sin\beta=\mp\sqrt{11/12}\).
%Hence, as we approach the cusp \(\sin\alpha\to+\sqrt{2/3}\), the right lobe contracts, whereas when we approach \(\sin\alpha\to-\sqrt{2/3}\), the left lobe contracts.

In particular, this implies that there is no monodromy in the action \(I(j, w)\).
The reason is that ``pleat'' implies that it is not possible to find a continuous loop of cylinders \(S^1\times S^1 \times \mathbb{R}\) in the bifurcation diagram that goes around the line of hyperbolic critical values. 
Instead, such a family goes from the sheets of left orbits to the right-sheet and ends at the pleat boundaries, i.e.~the elliptic lines in the bifurcation diagram.

\section{Periodic Orbits}

\label{sec:periodic-subsystem}

In this section, we characterise (quasi-)periodic orbits using the rotation and dilation numbers.
Periodic orbits occur only when \(H=0\) \cite{Montgomery_2015}, because otherwise \(\dot W = \{ W, H \} = 2 H\) has constant sign.
On \(H=0\) the orbits are quasi-periodic iff the dilation number \(D\) vanishes.
The following theorem gives a characterisation of periodic orbits.

\begin{theorem}
    \label{thm:quasi-periodic-orbits}
(Quasi-)periodic orbits occur when \(H=0\), \(W=0\), and for all \(J\in \R\).
When \(w=0\), the rotation number \(R(j,0)\) is a smooth monotonically decreasing function \(R:[0,\infty)\to(0,1]\) and odd. 
In other words, each rotation number \(R\) corresponds to a unique family of orbits \(\{H=0,W=0,J=j\}\).
%, equivalent under rotations and dilations.
\end{theorem}

For the proof we need a lemma concerning the limits of the rotation number.  
% This behaviour is generic of the rotation number even when \(w\) is non-zero.

\begin{lemma}
\label{lem:limit}
The rotation number has the limits
\begin{equation}
R(j,0)\to0\ \text{ as } j\to\pm\infty
\qquad\text{and}\qquad
R(j,0)\to\pm1 \text{ as } j\to 0^\pm.
\end{equation}
\end{lemma}

\begin{proof}

To determine the limits of \(R\) we transform the integral. Consider the case \(j \geq 0\).
When \(w=0\), the polynomial \(P\) has two real and two complex zeros
\(z=\pm r,\pm i/r\), where
\(j^2=\frac{1}{4}(r^{-2}-r^2)\) and \(r\in[-1,1]\).
Using even symmetry of the integral we can restrict to positive \(z\).
We can then transform the integral by three successive transformations:
first \(z_1=z^2\), 
then the Joukowsky-type transformation \(1/z_2 = z_1^{-1}-z_1\), and 
finally \(z_3=4j^2z_2\).
%
%The non-polynomial transformation works as a factor \(z_1\) of \(P\) cancels.
An intermediate step is to write \(P = z_1 ( z_2^{-1} - 4 j^2)\), and
the differentials satisfy
\(dz/z =  (1+4z_2^2)^{-1/2} (dz_2/z_2)\).
This gives the hypergeometric integral
\begin{equation}
    \label{eqn:R-w0-new-integral}
    R(j,0)
    =\frac{1}{\pi} 
    \int_0^1 \frac{\sqrt{x}\, \intd x}{\sqrt{(4j^4+x^2)(1-x)}}
    \, .
\end{equation}
This is a smooth function of \(j\) and we can pass to the limit \(j\to0\), which gives an elementary integral
and so \( R \to 1 \).
To see the behaviour at infinite \(j\), the integrand can be expanded as a power series in \(1/j^2\).
The limit \(j^2\to\infty\) of \(R\)  is thus zero. 
To obtain the limits in the case where \(j \leq 0\) use  that \(R\) is an odd function of \(j\). 
\end{proof}
The hypergeometric integral has series expansion given by the hypergeometric function \({}_3F_2\) \cite[\S 16.8]{DLMF} .
%\[
%R(j,0) = \frac{1}{4j^2} \, {}_3F_2\!\left(\frac{1}{2}, \frac{3}{4}, \frac{5}{4};\, 1, \frac{3}{2};\, -\frac{1}{4j^4}\right) \,.
%=
%\frac{1}{4j^2} \sum_{n=0}^{\infty} \frac{(-1)^n}{2n+1} \binom{4n+1}{2n} \frac{1}{(64 j^4)^n}\,.
%\]
 The limit \(j \to 0\) is regular and can be written as a linear combination of hypergeometric functions, see \cite[\S 16.8]{DLMF}.

\begin{proof}[Proof of Theorem~\ref{thm:quasi-periodic-orbits}]
The dilation number \(D(j,0)\) is zero as the integrand is odd and integrated over a symmetric interval.
Hence, quasi-periodic orbits occur when \(w=0\).

To show monotonicity we differentiate \(R(j,0)\).
The \(j\)-derivative of \eqref{eqn:R-w0-new-integral} gives the product of \(-j^3\sign(j)\) and a completely positive integral.
Hence \(dR/dj\) is negative everywhere on \(j>0\). 
Together with the limits from Lemma~\ref{lem:limit},
this demonstrates that \(R(j,0)\) is a bijection from \((0,\infty)\) to \((0,1)\).
Since \(R\) is odd, this result extends to all negative \(j\), and also implies that \(R(0,0)=0\).
The rotation numbers \(R \in (-1,1)\) are thus in unique correspondence to \(j\in \R\).
\end{proof}

\begin{figure}[htbp]
    \centering
    \includegraphics[width=0.7\linewidth]{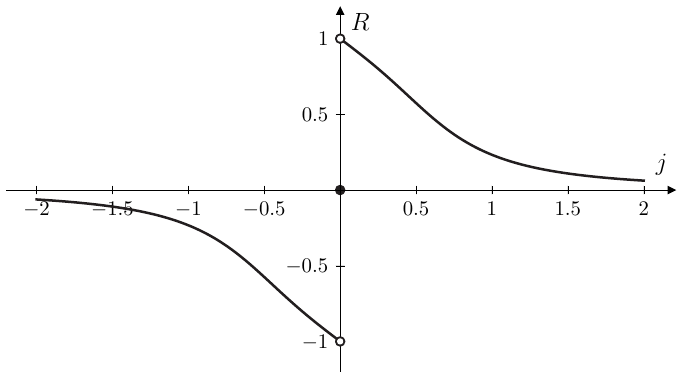}
    \caption{Plot of the rotation number \(R(j,0)\).}
    %\\
    \label{fig:periodic-rotation-number}
\end{figure}

The rotation number function is illustrated in Figure~\ref{fig:periodic-rotation-number}.
We can express the rotation number in terms of Legendre complete elliptic integrals of the 1st and 3rd kinds, \(K(k)\) and \(\Pi(n,k)\) respectively.
Using identity 214 of \cite{Byrd1971}
(assuming \(j\neq0\)),
    %At \(j=0\) the rotation number is \(R=0\), else it is determined by
    \begin{equation}
    \label{eqn:RJ-W0-rotation-number}
    R(j,0) = 
    \frac{\sign(j)\cos\vartheta}{\pi\sqrt{\sin\vartheta}}
    \Bigg(
    2 K(k)
    +
    \sum_{q=\pm1} q(\tan\vartheta+\sec\vartheta-q)\, \Pi(n_q,k)
    \Bigg),
\end{equation}
where
\(\tan\vartheta \defeq 2j^2\), the elliptic modulus is
\(k^2= \frac{1}{2}(1-\sin\vartheta)\),
and the elliptic characteristic is \(n_q = \frac{1}{2}(1-\sin\vartheta + q\cos\vartheta)\).
By odd symmetry of the function, we set \(R(0,0) = 0\).

The orbits are (quasi-)periodic whenever the rotation number \(R(j,0)\) is (ir)rational.
Per period \(T\) of \(u\), the orbits evolve under the flow-map \(\Phi_J^\varphi\), with plane rotation angle \(\varphi=2\pi R\), and do not dilate.
A rotation number of \(R = j/k\) corresponds to \(j\) windings of \(\theta \in S^1\) per \(k\) complete orbits of \(u\), and this behaviour can be seen in Figure~\ref{fig:periodic-orbits} in the introduction.

Since the value \(j=w=0\) is not a critical value of the energy-momentum map, we know that we can turn \(R\) into a smooth function
by changing the basis on the tori.
This would, for example, subtract 1 for \(j>0\) and add 1 for \(j<0\) resulting in an analytic rotation function of~\(j\).

\section{Self-Similar Orbits}

\label{sec:self-sim}

Having described the reconstruction procedure in Section~\ref{sec:reconstruction}, we can now discuss self-similarity.
A curve \(\zeta(t)=x(t)+iy(t)\) in the \(xy\)-plane \(\C\) is \emph{self-similar} if  
\(\zeta(t) = \exp( a t + i b t ) K(t)\), where \(K(t)\) is a periodic complex valued function.
% 
%Given a curve in phase space, we can project it to the \(xy\)-plane, 
Orbits are also self-similar in their projection to \(xyz\)-space if we allow for non-uniform scaling. 
Recall from the introduction, we define a curve to be self-similar in the Heisenberg group if it is invariant under the combined action of scaling and rotation.
Notice that if a curve is self-similar in the Heisenberg group, then it is also self-similar in the \(xy\)-plane.

% Throughout this section, let \(\gamma:\R\to T^*\HG\) be a solution curve of \(G=0\), and \(j=J(q,p)\) and \(w=W(q,p)\), where \((q,p)=\gamma(0)\).

\subsection{Relative Equilibria}

Equilibria in the reduced system become relative equilibria in the 3-dof system.
The velocities of the two remaining coordinates \(\theta,s\) at an equilibrium \((u, p_u) = (\alpha, -j/2)\) are
\begin{equation}
    \frac{d\theta}{d \tau}
    =  \sin\alpha\sqrt{\sec\alpha}
    \qquad \text{and} \qquad 
    \frac{ds}{d\tau} 
    =  \sqrt{ \cos \alpha }.
\end{equation}
At relative equilibria, 
%the velocities are constant and \(\theta\) and \(s\) are linear functions of \(\tau\).
%
the ratio of velocities 
\( d\theta/ds = \tan\alpha \)  is constant,
and the orbits can be parametrised in terms of \(s\in \R\).
An individual orbit is then a spiral on a paraboloid in configuration space 
%(see section~\ref{sec:fibres}) 
that spirals away from (or into when \(w<0\)) collision at the origin. 
A relative equilibrium orbit projected to the \(xy\)-plane can be written in complex form
\begin{equation}
\label{eqn:calpha}
    \zeta(\tau) = e^{(1+i\tan\alpha)c \tau}
    \zeta(0),
    \qquad
    \text{where }\,
    \frac{ds}{d\tau} = \sqrt{\cos\alpha} =: c
\end{equation}
and \(\zeta(0) = x(0)+iy(0)\) corresponds to the relative equilibrium.
Hence orbits corresponding to relative equilibria are self-similar in the \(xy\)-plane.
%
%While the coordinates spiral towards collision, the momenta spiral outward on a paraboloid. 
While the coordinates spiral outward, the momenta spiral towards the origin.
In full phase space, a relative equilibrium orbit is
\begin{equation}
    \gamma(\tau)
    =
    \left( \Phi_W^{c\tau} \circ \Phi_J^{c\tan \alpha\, \tau} \right) (\gamma(0) ).
\end{equation}
where \(\gamma(0)\) corresponds to a (lifted) relative equilibrium.
By projecting to configuration space, the orbits are self-similar in the Heisenberg geometry.

%As the symmetries commute, the combined action of rotation and dilation is
%\begin{equation}
%    \gamma(\tau+\sigma)
%    =
%    \Phi_W^{\sigma c} \circ \Phi_J^{\sigma c\tan\alpha} \circ \gamma(\tau),
%\end{equation}
%for all \(\tau,\sigma\in \R\).

%Along the elliptic line of equilibria, the quantities \(cT/2\pi\) and \(c\tan\alpha\, T/2\pi\) are the dilation and rotation numbers respectively, where \(T\) is the limit of the period.

For equilibria of the reduced system, \(r = \sqrt{\cos\alpha} \tan\alpha\) and \(d = \sqrt{\cos\alpha}\).
Since equilibria have an arbitrary ``period'' \(T\), only the ratio \(r:d = \tan\alpha\) is uniquely defined. 
For the elliptic case, the neighbouring periodic orbits in the reduced systems limit to a non-zero period 
\(T = 2\pi \sqrt{\cos\alpha/(\sin^2\alpha - 2\cos^2\alpha)}\,\).
Using this we can define \(d = D = cT / (2 \pi)\) and \(r = R = cT \tan\alpha/( 2 \pi)\), where \(R\) and \(D\) are the limiting values of the rotation and dilation numbers.
%using the limiting values of the rotation number \(R\) and dilation number \(D\). 
%
However, for the hyperbolic case,
\(T,R,D\) diverge, so there is no way to define a unique \(r\) and \(d\). 
In the next section on relative periodic orbits, this non-uniqueness is removed because there is a non-zero minimal period \(T\). 
Hence, we will show that for all relative periodic orbits with non-zero minimal period \(r=R\) and \(d=D\).
On the separatrix the velocities \(d\theta/d\tau\) and \(ds/d\tau\) are not constant. 
As the motion in the reduced 1-dof system is not periodic, these orbits are \emph{not} self-similar, but only asymptotically self-similar as \(u\) limits to \(\alpha\).

\subsection{Relative Periodic Orbits}

\label{sec:self-sim-periodic}

\begin{figure}[btp]
    \centering
    \includegraphics[width=0.5\linewidth]{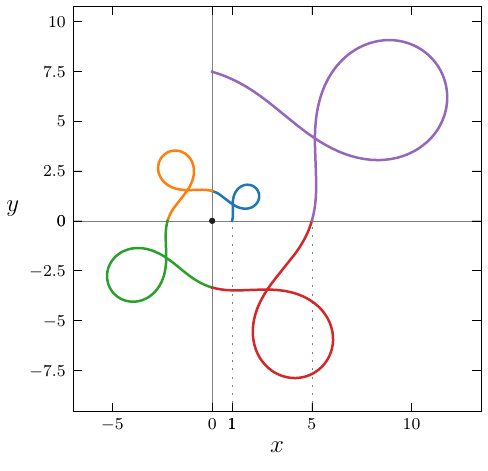}
    \caption{
    Self-similar type-i orbit projected onto the \(xy\)-plane.
    Each coloured lobe is the orbit evolved over a period \(T\).
    The black dot represents the sun/origin.
    The rotation number and dilation factors are \(R=1/4\) and \(\lambda=\exp(2\pi D) = 5^{1/4}\).
    Orbit has initial conditions \((x,y,z)=(1,0,0)\) and \(w\approx0.2772\), \(j\approx0.9157\).
    }
    \label{fig:self-sim-orbits}
\end{figure}

Consider a periodic orbit \(u(\tau+T) = u(\tau)\) with period \(T\).
The velocities  \(\dot{s}\) and \(\dot{\theta}\) are thus periodic and integrating the ODEs \eqref{eqn:theta-eom} the solutions can be split into an average part and a periodic part:
\begin{equation} 
    \label{eqn:coords}
    s(\tau) = \omega D\tau + f(\tau)
    \qquad\text{and}\qquad
    \theta(\tau) = \omega R\tau + g(\tau),
\end{equation}
where \(\omega = 2\pi/T\) and \(f,g\) are \(T\)-periodic functions,
such that \(s(\tau + T) - s(\tau) = 2\pi D\) and \(\theta(\tau+T) - \theta(t) = 2 \pi R\) as required. 
This brings us to our main result .
\begin{theorem}
    \label{thm:self-sim-orbits}
    Let \(\gamma:\R \to T^*\HG\) be a solution curve of the Hamiltonian vector field of \(G\) such that \(G=0\), with \(\gamma(0)= (q,p)\).
    Let \(j=J(q,p)\) and \(w = W(q,p)\).
    Suppose the orbit is periodic in \((u,\dot{u})\) with period \(T(j,w)\).
    Then for all time \(\tau\in\R\),
    \begin{equation}
        \label{eqn:self-sim-phase-space}
        \Phi_W^{2\pi D} \circ \Phi_J^{2\pi R} \circ \gamma(\tau) = \gamma(\tau+T),
    \end{equation}
    where \(R(j,w)\) and \(D(j,w)\) are the rotation and dilation numbers.
    Projecting to configuration space gives self-similar curves in \(\HG\). Projecting to \(x+iy \in \C\) gives self-similar curves in the plane.
\end{theorem}

\begin{proof}
Using Equation~\eqref{eqn:coords}, we express the orbit~\eqref{eqn:reconstruction}
in terms of rotation and dilation numbers.
Since the integrals \(J,W\) have vanishing Poisson brackets, the symmetry actions commute.
Thus,
\begin{equation}
    \label{eqn:curve-rot}
    \gamma(\tau) = \Phi_W^{\omega D \tau} \circ \Phi_J^{\omega R \tau} \circ F(\tau)
\end{equation}
where 
%\(\omega=2\pi/T\) and 
\(F(\tau+T)=F(\tau)\) is the \(T\)-periodic function
\begin{equation}
    \label{eqn:periodic}
    F(\tau) = \Phi_W^{f(\tau)} \circ \Phi_J^{g(\tau)} \circ L(u(\tau),\dot{u}(\tau)).
\end{equation}
% Since the symmetry actions commute equations~\eqref{eqn:curve-rot} and \eqref{eqn:self-sim-phase-space} are equivalent.
As the Hamiltonian vector field of \(G=0\) is complete, the expression holds for all time.
Evaluating \eqref{eqn:curve-rot} at \(\tau = \tau + T\) and using periodicity of \(f, g, u, \dot u\) gives the result. 

Projecting the orbit to configuration space give a self-similar curve in the Heisenberg group.
Projecting to the \(xy\)-plane gives
\begin{equation}
    \zeta(\tau) = e^{\omega(D+iR)\tau} \Pi F(\tau)
\end{equation}
where \(\Pi F\) is the projection of the \(T\)-periodic function \(F\) to the \(xy\)-plane. 
In complex notation,
\(
    \Pi F(\tau)
    =
%    e^{s_0+i\theta_0}
    e^{f(\tau)+ig(\tau)}\sqrt{\cos u(\tau)}
\), which follows from
combining \eqref{eqn:groupaction} and the inverse of \eqref{eqn:coordtrafo}.
Thus, the orbit is self similar in the \(xy\)-plane.
\end{proof}

%Here \(f,g\) are the periodic terms of coordinates \(s,\theta\).

\begin{figure}[htb]
    \centering
    \begin{subfigure}[]{0.45\linewidth}
        \centering
        \includegraphics[width=\linewidth]{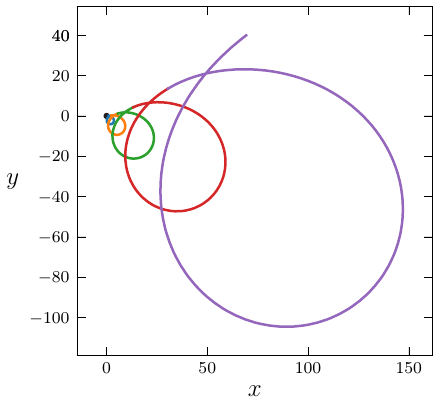}
        \caption{Left orbit, rotation number \(R=1/60\).
        Initial condition \((x,y,z)=(1,0,-2.25)\).}
    \end{subfigure}
    \hfill
    \begin{subfigure}[]{0.45\linewidth}
        \centering
        \includegraphics[width=\linewidth]{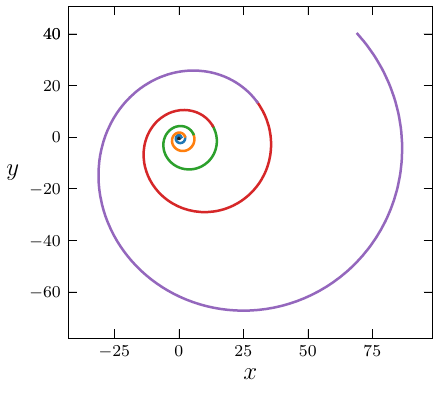}
        \caption{Right orbit, \(R=61/60\), with
        initial condition \((x,y,z)=(1,0,1.75)\).}
    \end{subfigure}
    \caption{Self-similar left and right type-ii orbits projected onto the \(xy\)-plane.
    Each coloured lobe is the orbit evolved over a period \(T\), and the black dot indicates the origin.
    The integrals are \(w=1.3875\), \(j=0.1583\), with dilation factor \(\lambda=\exp(2\pi D) = 80^{1/5}\).
    After five periods, the orbits evolve to \((x,y)=(40\sqrt{3},40)\).
    }
    \label{fig:left-right-orbits}
\end{figure}

In other words, the combined action of dilation and rotation is  a time translation, and the curves in phase space are invariant under the action.
Note that the form of Equation~\eqref{eqn:self-sim-phase-space} is typical for integrable system,
however, self-similarity comes from the symmetry actions having particular geometric meaning.
An example of a self-similar relative periodic orbit is illustrated in Figure~\ref{fig:self-sim-orbits}, and an example of left and right type-ii orbits are illustrated in Figure~\ref{fig:left-right-orbits}.

\subsection{Time Transformation and Collisions}

\label{sec:time-transform}

So far, our analysis has only involved the rescaled time \(\tau\).
In this final section, we translate the orbits back into original time \(t\).
Let \(I\) be the principle time domain of the Hamiltonian vector fields generated by \(H\).
The time transformation map \(t:\R\to I\) from time \(\tau\) to the original time \(t\) is
\begin{equation}
    t(\tau) = \int_0^\tau \exp(2s(\eta))\, \intd \eta,
\end{equation}
where the \(s\) coordinate of a solution curve is parametrised in time \(\tau\).
The map is a diffeomorphism, and the domain is all real time, since \(G\) generates complete Hamiltonian vector fields.
Hence, the orbits of \(G=0\) are those of \(H=0\), but with collisions stretched out to infinite time.
That is, the limit \(\tau\) to infinity determines whether the system exhibits finite time blow up
and computes the collision time.
We write the radius on the Heisenberg group as
\(\rho = \left( (x^2+y^2)+16z^2 \right)^{1/4} = \exp(s)\), with \(\rho_0 = \exp(s_0)\) and \(s_0=s(0)\).

\paragraph{Relative Equilibria.}
At relative equilibria \((u,p_u) = (\alpha,-j/2)\), the transformation from time \(\tau\) to time \(t\) is 
\begin{equation}
    t(\tau) = \frac{\rho_0^2}{2c}\left( e^{2c\tau} - 1 \right),
\end{equation}
where \(c\) is defined in \eqref{eqn:calpha}.
% \(c = {ds}/{d\tau} = \sign(w)\sqrt{\cos{\alpha}}\).
The limit \(c\tau\to-\infty\) gives the collision time
\begin{equation}
    \coltime = -\frac{1}{2} \sign(w)\rho_0^2\sqrt{\sec{\alpha}},
\end{equation}
which is finite. 
Reversibility gives the sign for negative \(w\).
Interestingly, the collision time has a lower bound of \(\rho_0^2/2\) and is monotonically increasing with respect to \(\alpha>0\).
%, and smooth across the parabolic critical value.

\paragraph{Separatrix.}
%For orbits along the separatrix, the time transformation is more complicated.
At a critical value in the bifurcation diagram, the velocity of \(s\) is
\begin{equation}
    \frac{ds}{d\tau} = 
    \sqrt{\cos\alpha}\cos (\alpha-u)
    +
    \frac{1}{2} \sin\alpha\sqrt{\sec\alpha} \sin (\alpha-u).
\end{equation}
As an orbit on the separatrix approaches the equilibrium \(u=\alpha\) the first term dominates. %, which is the relative equilibrium case.
Again, this implies a finite collision time.

%Since it takes infinite \(\tau\)-time to reach the equilibrium, this implies finite time blow up.

\paragraph{Relative Periodic Orbits.}

% we say that an orbit of \(H=0\) is \emph{\(\tau\)-time periodic} if the orbit 
%in total phase space \(T^*\HG\) 
%projected onto \((u,\dot{u})\) is periodic in \(\tau\)-time.

Consider an orbit of \(G=0\) that is periodic 
with period \(T\).
In contrast to Section~\ref{sec:self-sim-periodic} here we require that the average of \(f(\tau)\) is zero and extract the average \(s_0\):
\( s(\tau) =  s_0 + \omega D \tau + f(\tau)\),
where \(D(j,w)\) is the dilation number,
\(\omega=2\pi/T\),
and \(f\) is a \(T\)-periodic function with average \(0\).

When the dilation number \(D\) is zero, 
the \(u\) coordinate of an orbit has \(t\)-time period
\begin{equation}
    \bigTau = t(\tau+T) - t(\tau)
    = t(T)
    = \rho_0^2\int_0^{T} \exp( 2f(\eta))\, \intd \eta,
\end{equation}
which depends on \(s_0\) and not \(u\).
The time transformation satisfies
\(t(\tau+nT) = nt(T) + t(\tau)\) 
and hence there is no finite-time blow up for these orbits.
%, and the Hamiltonian vector fields of \(H=0\) are complete.

%Although the orbits are periodic in \(\tau\)-time, the corresponding time interval in \(t\)-time is generically dilating and depend on the coordinate \(s\).

However, when the dilation number is non-zero, the orbits of \(H=0\) are no-longer periodic and blow up in finite time.
This is a consequence of the fact that \(t(\tau)\) splits into factors that are an exponential time scaling and a periodic modulation.

\begin{proposition}
    \label{prop:time-scaling}
    Consider an orbit of \(G=0\) that is periodic in \(u\) with \(\tau\)-time period \(T(j,w)\) and
    non-zero dilation number \(D(j,w)\).
    The time transformation can be written 
    as
    \begin{equation}
        \label{eqn:time-splitting}
        t(\tau) = \lambda^{2\tau/T}h(\tau) - h(0),
    \end{equation}
    where \(\lambda = \exp(2\pi D)\),
    and \(h(\tau)\) is a \(T\)-periodic function with non-zero average.
    %The value \(-h(0)=\coltime\) is the collision time
    The collision time \(\coltime=-h(0)\) is
    \begin{equation}
        \coltime =
         \frac{1}{1-\lambda^2} \,t(T)
         =
        \frac{1}{1-\lambda^2} \,
        \rho_0^2\int_0^T \lambda^{2\tau/T}e^{2f(\tau)}\,\intd\tau,
        %t(T).
    \end{equation}
    which depends on initial conditions \(s_0\), \(u(0)\), and \(du/d\tau(0)\).
    Collisions occur in the future when \(D<0\), and in the past when \(D>0\).
\end{proposition}

\begin{proof}
    The integral is over the exponential of a function of a function with linear and periodic terms. 
    Thus
    consider the ansatz that \(t(\tau)\) factors into a periodic function \(h(t)\) and an exponential scaling
    \(t(\tau) = \exp({2\omega D\tau})\,h(\tau)+A\).
    This implies that \(h\) satisfies 
    \(\dot{h}+2\omega Dh=\exp(2s_0+2f)\).
    The  solution is
    \(h(\tau) = e^{-2\omega D\tau} \left(
    t(\tau) + h(0)
    \right)\),
    which implies \(A = -h(0)\).
    Moreover, for \(h\) to be periodic, the expression
    \begin{equation}
        h(\tau+T) - h(\tau)
        =
        e^{-2\omega D \tau}\left(
            t(T)
            %\int_0^T e^{2\omega D \eta}e^{2s_0+2f} \intd \eta 
            + (1-\lambda^2)h(0)
        \right)
    \end{equation}
    must be zero,
    and this determines \(h(0)\) uniquely.
    Future collisions occur if \(D <0\) and past collisions occur if \(D>0\).
    The collision time is then computed by sending \(\tau D\to-\infty\), 
    and hence \(h(0) = -t_{col}\).
\end{proof}

If we attempt to compute the period of the 
reduced system,
Proposition~\ref{prop:time-scaling} implies
\begin{equation}
    t(\tau+(n+1)T) - t(\tau + nT)
    =
    \lambda^{2n}t(T) +\lambda^{2n}(\lambda^2-1)t(\tau),
\end{equation}
which is dependent on time \(\tau\) when \(\lambda\neq1\).
The time between successive complete orbits of \(u\) form a geometric sequence, giving the collision time formula.
Consequently, an orbit of \(H=0\) in full phase space \(T^*\HG\) is periodic only when \(D=0\).

%An orbit in full phase space \(T^*\HG\) is periodic in \(t\)-time iff it is periodic in \(\tau\)-time,
%i.e.\
%In other words, 
%orbits of \(H=0\) are periodic only when \(D=0\).

\paragraph{Discussion.}

An immediate consequence of Theorem~\ref{thm:self-sim-orbits} and Proposition~\ref{prop:time-scaling} is that the orbit \(\gamma:I\to\R\) of \(H=0\) is completely determined by the fundamental time domain \([0,t(T))\).
Dods and Shanbrom \cite{Dods_2021} used this property to prove that the orbits, up to collision, are self-similar in phase space by 
acting on the curve segment \(\gamma[0,t(T))\) with the Carnot dilation \(\Phi_W\) and rotation \(\Phi_J\) maps and gluing together copies ad infinitum.
Time can be rescaled from the fundamental time domain to the \(n\)-th copy by evaluating the map \(t(\tau+nT)\) in terms of \(t(\tau)\) and \(t(T)\).

However, \cite{Dods_2021}'s description assumes that \(W^2\leq1\), and their rotation and dilation numbers cannot be computed analytically.
Consequently, we have extended their proof of self-similarity to almost every orbit of \(H=0\), and given explicit analytic formulae to compute \(R\) and \(D\) in terms of \(j,w\).
The only exception are orbits on the separatrix in the reduced system, which are only asymptotically self-similar.
Our results also extend their result on finite time blow up to every orbit that is not (quasi-)periodic.

\section{Concluding Remarks}

In this paper we have established that the orbits of the Kepler--Heisenberg zero-energy level set are self-similar for almost every 
value of the integrals \(J,W\).
Along the line of hyperbolic critical values in the bifurcation diagram, the orbits are only asymptotically self-similar if they evolve along the separatrix in the reduced system.
Likewise we found that every orbit with non-zero dilation number has a finite collision time, i.e.\ exhibits finite time blowup.
In Theorem~\ref{thm:quasi-periodic-orbits}, we showed that quasi-periodic orbits occur when \(W=0\), and that these orbits are described by a unique rotation number for each \(J\geq0\).
These two results generalise Shanbrom and Dods' theorem concerning self-similar orbits \cite{Dods_2021}, and prove their conjecture concerning quasi-periodic orbits \cite{Dods_2018}.

We found that the system bifurcates into two regions whose level sets consist of one family and two disjoint families of orbits, respectively.
At regular values the connected components of the fibres are topologically the cylinder \(S^1\times S^1 \times \R\), and this simple topology enables us to construct rotation and dilation numbers.
The action integrals and rotation numbers do not experience monodromy.

\paragraph{Self-Similarity.}

It would be interesting to study more examples of Hamiltonian systems with self-similar orbits.
Symmetry reduction by independent rotation and dilation integrals of motion gives a natural way to identify self-similar orbits.
On Euclidean space dilation is isotropic scaling, whereas on the Heisenberg group it is Carnot dilation.

%\footnote{Q: Write what the dilation integral is for Euclidean and for Heisenberg?}
The central potential problem in Euclidean space
\(H=\frac{1}{2}(p_x^2+p_y^2 + p_z^2)-(x^2+y^2+z^2)^{-1}\) is self-similar.
On the Heisenberg geometry,
potentials of the form
\(U=\frac{1}{r}F(z/r)\), where \(r=x^2+y^2\) and \(F\) is an arbitrary differentiable function, will give rise to self-similar orbits.

\paragraph{Open Problems.}

Although we have strong numerical evidence, we lack a formal proof that the dilation number \(D(j,w)\) vanishes iff \(w=0\) (Conjecture~\ref{conjecture-dilnum-zeros}).
If true, then the periodic orbits of the Kepler--Heisenberg problem for all energies would be completely identified by Theorem~\ref{thm:quasi-periodic-orbits}.

For orbits of the original Hamiltonian \(H\) with non-zero dilation numbers, collisions with the central sun occur at finite time.
By considering the Hamiltonian \(G=e^{2s}H\), we have postponed the collisions by  stretching them out to past/future infinite time.
It remains open if the collision with the central sun can be regularised.

What is the dynamics of the system when the energy is non-zero?
When \(H\neq0\), only \(J\) remains an integral and the system is not integrable.
%In this setting, \(\tau\)-time is no longer adapted to these orbits, and the system cannot be reduced to a 1-dof system.
Numerics suggests that if the initial value of dilational momentum \(p_s\) is sufficiently small, then the orbits collide with the origin and experience finite time blow up.
McGehee blow-up of the origin may elucidate the dynamics near collision and help determine how to regularise the collision.

% If we blow-up the origin, then orbits on this boundary manifold are identical to those on the zero-energy level set. 
% Meaning orbits that collide with the central sun, limit towards these integrable orbits.

\section*{Acknowledgements}

JH Skelton would like to thank AMSI for funding the initial part of the research as part of the 2022 Vacation Research Scholarship. HR Dullin was supported by ARC grant DP210101102 and ARC grant DP210100951.
All figures were produced using Python.

\bibliographystyle{alpha}
\bibliography{bib}

\end{document}